\documentclass[11pt,a4paper]{amsart}
\usepackage{a4wide}
\usepackage{amsmath,amssymb,amsthm,mathtools}
\usepackage{microtype}
\usepackage[colorlinks=true,linkcolor=blue,citecolor=blue,urlcolor=blue]{hyperref}
\hypersetup{pdftitle={High multiplicity for the planar logarithmic Minkowski problem},
pdfauthor={Matteo Novaga and Alina Stancu},
pdfkeywords={logarithmic Minkowski problem, anisotropic curvature flow, multiplicity}}
\newtheorem{theorem}{Theorem}[section]
\newtheorem{proposition}[theorem]{Proposition}
\newtheorem{lemma}[theorem]{Lemma}
\newtheorem{corollary}[theorem]{Corollary}
\theoremstyle{remark}
\newtheorem{remark}[theorem]{Remark}
\newcommand{\Sone}{\mathbb S^1}
\newcommand{\indsh}{\operatorname{ind}_{\mathrm{shape}}}
\newcommand{\spec}{\operatorname{spec}}
\newcommand{\Id}{\mathrm{Id}}
\newcommand{\Sa}{\mathcal S}

\title{High multiplicity for the planar logarithmic Minkowski problem}
\author{Matteo Novaga}
\address{Dipartimento di Matematica, Universit\`a di Pisa,
Largo Bruno Pontecorvo 5, 56127 Pisa, Italy}
\email{matteo.novaga@unipi.it}
\author{Alina Stancu}
\address{Department of Mathematics and Statistics, Concordia University,
1455 De Maisonneuve Blvd. W., Montreal, QC H3G 1M8, Canada}
\email{alina.stancu@concordia.ca}
\date{}
\subjclass[2020]{52A40, 53E10, 34B15, 35B32}
\keywords{Logarithmic Minkowski problem, anisotropic curvature flow,
self-similar solutions, Morse index}

\begin{document}
\begin{abstract}
In sharp contrast with the uniqueness of solutions to the planar logarithmic Minkowski problem in the origin-symmetric setting, we establish arbitrarily large multiplicity of smooth, strictly convex solutions symmetric with respect to the \(x\)-axis. More precisely, for the family of densities \(f_a(\theta)=1+a\cos\theta\), \(0<a<1\), we prove that the set of reflection-symmetric solutions is finite for each fixed \(a\), but its cardinality is bounded below by
\[
\frac{\sqrt7}{2\pi}\log\frac1{1-a}-C,
\]
for some constant \(C\) independent of \(a\). Moreover, this multiplicity persists under sufficiently small symmetric perturbations of the density, for every \(a\) outside a discrete set of critical parameters \(a_j\). 
\end{abstract}

\maketitle
\raggedbottom

\section{Introduction}

The logarithmic Minkowski problem, originating in Lutwak's \(L_p\)-Brunn--Minkowski theory and developed in its modern form by Böröczky, Lutwak, Yang, and Zhang \cite{BLYZ2013}, asks for a convex body containing the origin in its interior with prescribed cone-volume measure. The problem has stimulated extensive research in geometric analysis, particularly concerning the existence, uniqueness, and stability of convex bodies with prescribed geometric measures, as well as the closely related logarithmic Brunn--Minkowski inequality \cite{BLYZ2012,BLYZ2013}.
 For a broad overview of the subject and its developments, we refer the reader to the comprehensive survey by Böröczky \cite{BoroczkySurvey}.

In the planar setting, the problem can be formulated as follows. Given a positive function \(f\) on \(\Sone\), we seek a positive \(2\pi\)-periodic support function \(h\) satisfying
\begin{equation}\label{eq:general}
 h(h''+h)=f,\qquad h>0,\qquad h(\theta+2\pi)=h(\theta).
\end{equation}
Here, primes denote derivatives with respect to the outward-normal angle \(\theta\). The cone-volume measure of the corresponding body \(K\) is
\begin{equation}\label{eq:cone}
 dV_K=\tfrac12h(h''+h)\,d\theta.
\end{equation}
Every positive solution of \eqref{eq:general} determines a smooth, strictly convex body containing the origin in its interior, since its radius of curvature \(h''+h=f/h\) is positive.

While the origin-symmetric planar logarithmic Minkowski problem admits a unique solution, relaxing origin symmetry leads to a significantly different picture. We show that arbitrarily large multiplicity can occur even within the class of convex bodies symmetric with respect to a fixed axis.

More precisely, we first establish this multiplicity for the explicit family
\begin{equation}\label{eq:family}
 f_a(\theta)=\psi_a(\theta)=1+a\cos\theta,\qquad 0\leq a<1.
\end{equation}
Since \(\psi_a''+\psi_a=1\), the function \(h=\psi_a\) solves \eqref{eq:general}, and the corresponding convex body is the unit disk translated by \(ae_1\).   Thus, the equation we study is
\begin{equation}\label{eq:ode}
 h''+h=\frac{\psi_a}{h},\qquad h>0.
\end{equation}

Let $\Sa_a$ denote its positive $2\pi$-periodic solutions, and let
$\Sa_a^{\mathrm{ref}}$ denote those satisfying
$h(-\theta)=h(\theta)$. The latter condition is equivalent to the
Neumann boundary conditions $h'(0)=h'(\pi)=0$ on $[0,\pi]$.

Throughout the paper, reflection invariance refers to
$\theta\mapsto-\theta$, whereas origin symmetry corresponds to
$h(\theta+\pi)=h(\theta)$. We call a perturbation reflection-even
if it is invariant under reflection, and reflection-odd if it
changes sign under reflection. These correspond to the cosine
and sine Fourier sectors, respectively.

The density \eqref{eq:family} is reflection-invariant, but not origin-symmetric, when \(a>0\). We count solutions as distinct support functions with respect to the prescribed origin. Note that all the corresponding convex bodies have the same area,
\begin{equation}\label{eq:area}
|K|=\tfrac12\int_{\Sone}h(h''+h)\,d\theta
=\tfrac12\int_{\Sone}f_a\,d\theta=\pi.
\end{equation}

There is also a curvature flow interpretation. For the surface
tension $\psi_a$, with mobility $\psi_a$, the outward normal velocity is
\begin{equation}\label{eq:velocity}
 V=-\psi_a(\nu)(\psi_a''+\psi_a)(\nu)\kappa
   =-\psi_a(\nu)\kappa.
\end{equation}
The one-homogeneous extension of $\psi_a$ is positive away from the
origin and strictly elliptic for $a<1$. A solution of \eqref{eq:ode}
generates a homothetically shrinking solution to the flow with support function
$\sqrt{-2t}\,h$, $t<0$. We call $h=\psi_a$ the Wulff solution.

The surface energy and mobility play different roles here. For a smooth
strictly convex curve whose enclosed domain has support function $h$, its arclength element
is $ds=(h+h'')\,d\theta$ and the anisotropic perimeter
associated with a surface tension $\gamma$ is
\begin{equation}\label{eq:anisotropic-perimeter}
 P_\gamma(h)
 =\int_{\Sone}\gamma(\theta)(h+h'')\,d\theta
 =\int_{\Sone}(\gamma+\gamma'')(\theta)h(\theta)\,d\theta.
\end{equation}
Since $\psi_a+\psi_a''=1$, for our family of densities, this reduces to
\begin{equation}\label{eq:isotropic-perimeter}
 P_{\psi_a}(h)=\int_{\Sone}h\,d\theta=P(K),
\end{equation} which is the usual, Euclidean, perimeter.
Thus, 
the anisotropy of the flow \eqref{eq:velocity} lies entirely in its
mobility. Consequently, Theorem~\ref{thm:main} also yields arbitrarily many distinct convex homothetic shrinkers for the Euclidean perimeter flow with the \emph{same} anisotropic mobility \(m=\psi_a\), see also Corollary~\ref{cor:explicit}. The normalized profiles of all shrinkers enclose area \(\pi\), and the corresponding evolutions \(K_t=\sqrt{-2t}\,K\), \(t<0\), satisfy \(|K_t|=-2\pi t\).
 Indeed, a circular support function $h=R+b\cdot\nu$ satisfies
$h(h+h'')=\psi_a$ only when $R=1$ and $b=ae_1$.
Therefore, the Wulff solution is the only circular shrinker, and the
isoperimetric inequality shows that all non-Wulff shrinkers have
perimeter strictly greater than $2\pi$.

The stationary shrinker equation has its own variational formulation.
For a fixed positive density $f$, let
\begin{equation}\label{eq:variational-functional}
 \mathcal F_f(h)
 =\frac12\int_{\Sone}(h^2-|h'|^2)\,d\theta
   -\int_{\Sone}f(\theta)\log h(\theta)\,d\theta.
\end{equation}
Its Euler--Lagrange equation is \eqref{eq:general}, and its Hessian at the Wulff solution \(h=\psi_a\) is precisely the quadratic form \eqref{eq:Q} below. Unlike the second variation of perimeter under an area constraint, whose quadratic form at a unit disk is independent of its center, this Hessian contains the parameter-dependent term \(1/\psi_a\). This dependence plays a crucial role in the spectral analysis, leading to the growth of the shape index and, ultimately, to the multiplicity of solutions.

To study the stability of the Wulff solution and identify possible bifurcations, we consider the linearization of the rescaled support-function flow
\[
\partial_\tau h=h-\frac{\psi_a}{h''+h}
\]
at \(h=\psi_a\). The resulting linear operator is
\begin{equation}\label{eq:L}
 L_a u=u+\psi_a(u''+u).
\end{equation}
This operator is self-adjoint in the weighted space \(L^2(\Sone,\psi_a^{-1}\,d\theta)\), has compact resolvent, and its associated quadratic form is
\begin{equation}\label{eq:Q}
 Q_a[u]=\int_{\Sone}\left(\frac{u^2}{\psi_a}+u^2-|u'|^2\right)d\theta.
\end{equation}
Three of its eigenfunctions correspond to geometric variations of the Wulff solution: dilation and translations in the two coordinate directions. More precisely,
\begin{equation}\label{eq:geometric}
 L_a\psi_a=2\psi_a,\qquad
 L_a\cos\theta=\cos\theta,\qquad
 L_a\sin\theta=\sin\theta.
\end{equation}
To distinguish genuine shape instabilities from these geometric modes, we define the \emph{shape index} \(\indsh(\psi_a)\) as the number of strictly positive eigenvalues of \(L_a\), counted with multiplicity, after excluding these three geometric eigendirections.

\medskip

Our main results are as follows.

\begin{theorem}\label{thm:main}
There exists an increasing sequence of parameters
\[
0<a_1<a_2<\cdots<1,\qquad a_j\longrightarrow1,
\]
such that, for every $a\in(0,1)$, the number of
reflection-symmetric solutions of \eqref{eq:ode}
is finite and satisfies
\begin{equation}\label{eq:multiplicity}
\#\Sa_a^{\mathrm{ref}}\geq 2k(a)+1,
\qquad
k(a)=\#\{j\geq1:a_j<a\}.
\end{equation}

Moreover, as $a\uparrow1$,
\[
k(a)=\frac{\sqrt7}{4\pi}
\log\frac1{1-a}+O(1).
\]
Consequently, there exists a constant $C$,
independent of $a$, such that
\begin{equation}\label{eq:quantitative-multiplicity}
\#\Sa_a^{\mathrm{ref}}
\geq
\frac{\sqrt7}{2\pi}\log\frac1{1-a}-C.
\end{equation}
In particular, the number of reflection-symmetric
solutions grows without bound as $a\uparrow1$.
\end{theorem}

\begin{theorem}\label{thm:spectral}
The parameters $a_j$ in Theorem~\ref{thm:main}
are precisely the values at which the linearized
operator $L_a$ has a nontrivial kernel.
At each $a_j$, this kernel is two-dimensional,
with one reflection-even and one reflection-odd
eigenfunction. In each symmetry sector, a simple
eigenvalue crosses zero transversely from
negative to positive as $a$ increases.

The shape index of the translated-disk solution
is given by
\begin{equation}\label{eq:index}
\indsh(\psi_a)=2k(a).
\end{equation}
More precisely, as $a\uparrow1$,
\begin{equation}\label{eq:asymptotic}
k(a)=\frac{\sqrt7}{4\pi}
\log\frac1{1-a}+O(1),
\qquad
\indsh(\psi_a)=\frac{\sqrt7}{2\pi}
\log\frac1{1-a}+O(1).
\end{equation}
Consequently,
\begin{equation}\label{eq:threshold-asymptotic}
\log\frac1{1-a_j}
=\frac{4\pi}{\sqrt7}j+O(1).
\end{equation}
\end{theorem}

Theorem \ref{thm:spectral} reflects the spectral analysis that identifies the critical parameters at which the translated-disk solution acquires additional unstable modes, while the shooting argument converts this information into pairs of distinct reflection-symmetric solutions for each fixed \(a\), which is the object of Theorem \ref{thm:main}. Although our construction takes place within the reflection-symmetric class, the resulting multiplicity lower bound also applies to the unrestricted problem. 

The following corollaries provide explicit examples exhibiting arbitrarily large multiplicity and show that this phenomenon persists under small reflection-symmetric perturbations of the prescribed density.

\begin{corollary}\label{cor:explicit}
For every integer $m\geq1$, the explicit parameter
\begin{equation}\label{eq:explicit}
 a^{(m)}=1-\tfrac12e^{-8(m+2)}
\end{equation}
satisfies
\[
 \indsh(\psi_{a^{(m)}})\geq2m,\qquad
 \#\Sa_{a^{(m)}}^{\mathrm{ref}}\geq2m+1.
\]
For each $m$, this gives a single positive smooth strictly elliptic
anisotropy with at least $2m+1$ distinct smooth strictly convex shrinkers.
\end{corollary}

\begin{corollary}\label{cor:robust}
Let $a\in(0,1)\setminus\{a_j\}$ be fixed. Then there exists $\delta>0$ such
that every positive smooth reflection-invariant density $f$ with
$\|f-\psi_a\|_{C^1(\Sone)}<\delta$ admits at least $2k(a)+1$
distinct positive reflection-invariant solutions of
\eqref{eq:general}. Hence arbitrarily large multiplicity holds on
open sets of reflection-invariant smooth positive densities.
\end{corollary}

The logarithmic Minkowski problem and the broader \(L_p\)-Minkowski theory have generated a vast literature, addressing questions of existence, uniqueness, regularity, and stability, as well as their connections with geometric inequalities and curvature flows. In what follows, we recall results most directly related to the multiplicity phenomena investigated in this paper.
The equation \eqref{eq:general} is the $p=0$ case of the planar
$L_p$-Minkowski equation $h''+h=fh^{p-1}$, see
Chou--Wang \cite{ChouWang} and B\"or\"oczky--Lutwak--Yang--Zhang
\cite{BLYZ2013}. Nonuniqueness for smooth nonsymmetric planar
anisotropic shrinkers was established by Yagisita \cite{Yagisita}.
Chen--Li--Zhu \cite{ChenLiZhu} obtained existence results for
nonsymmetric measures and nonuniqueness for the logarithmic
Minkowski problem. The discrete planar problem was studied by Stancu
\cite{Stancu2002,Stancu2003}, the case of
quadrilaterals was subsequently analyzed by
Liu--Lu--Sun--Xiong \cite{LiuLuSunXiong}, and
further necessary conditions were obtained by
Baumbach \cite{Baumbach}.
Recently, Baumbach--Chen--Henk \cite{BaumbachChenHenk}
established nonuniqueness for arbitrary configurations
of at least four planar outer normals, for suitable
cone-volume data, as well as generic finiteness of the
solution sets for irreducible configurations in
arbitrary dimension. Their results primarily concern the discrete setting,
whereas here we establish arbitrarily large
multiplicity for an explicit family of smooth positive densities.

Uniqueness for origin-symmetric planar bodies is related to the
planar logarithmic Brunn--Minkowski inequality \cite{BLYZ2012}.
Uniqueness near constant curvature data was studied  by
B\"or\"oczky--Saroglou \cite{BoroczkySaroglou}, Hu--Ivaki
\cite{HuIvaki}, and B\"or\"oczky--Chen--Liu--Saroglou
\cite{BCLS}. Here multiplicity grows as $\min\psi_a\downarrow0$ and,
for sufficiently small $a$, we recover uniqueness in the full
periodic class, see Proposition~\ref{prop:small}.

For multiplicity results on the planar $L_p$ dual Minkowski
problem, see Jiang--Wang--Wu \cite{JiangWangWu} and
Liu--Lu \cite{LiuLu}. Both works treat constant prescribed
dual-curvature data, in parameter regimes distinct from the
nonconstant-density logarithmic Minkowski equation considered here.

For flow-based existence methods see B\"or\"oczky--Guan
\cite{BoroczkyGuan}. The
classification results of Li--Wan \cite{LiWan} and the recent
preprint of Tao \cite{Tao} concern the planar \emph{isotropic}
$L_p$ dual problem, whereas \eqref{eq:family} is a nonconstant
prescribed datum. The centered-body setting in the recent preprint
of Liu--Sun--Xiong \cite{LiuSunXiong} imposes a centroid condition
which is not imposed here.

The paper is organized as follows. In Sections~\ref{sec:jacobi}--\ref{sec:index}, we
identify the spectral crossings and establish the logarithmic index
growth. After the local bifurcation analysis in Section~\ref{sec:local}, we use
the shooting argument in Section~\ref{sec:shooting} to produce two
solutions for each crossed level, distinguished by their initial
values and nodal numbers. Finally, Du's a priori estimates
\cite[Theorem 1.3]{Du} provide the compactness needed to prove the finiteness result. 

\section{A Jacobi operator for the nongeometric spectrum}\label{sec:jacobi}

\begin{proposition}\label{prop:jacobi}
Let $
\ell^2(\{2,3,\ldots\})$ be the Hilbert space
 of sequences $
x=(x_2,x_3,x_4,\ldots)$ with
$\sum_{n=2}^\infty |x_n|^2<\infty$
and, on it, let 
 $T$ be the bounded self-adjoint Jacobi operator with zero diagonal and positive off-diagonal
entries
\begin{equation}\label{eq:T}
 T_{n,n+1}=T_{n+1,n}
 =\frac12\sqrt{\frac{(n^2-1)((n+1)^2-1)}
 {(n^2-2)((n+1)^2-2)}},\qquad n\geq2.
\end{equation}
The essential spectrum of $T$ is $[-1,1]$, and its eigenvalues above $1$
are simple and isolated. 
Moreover, for $0<a<1$, the operator $L_a$ has a nontrivial kernel
precisely when $a^{-1}$ is an eigenvalue of $T$ greater than $1$
\begin{equation}\label{eq:criterion}
 \ker L_a\ne\{0\}\quad\Longleftrightarrow\quad
 a^{-1}\in\spec(T)\cap(1,\infty).
\end{equation}
At each such value of $a$, the kernel is two-dimensional,
consisting of one reflection-even and one reflection-odd
eigenfunction. As $a$ increases through this value, the
corresponding eigenvalue in each reflection sector crosses
zero from negative to positive, with nonzero derivative.
Consequently, the shape index increases by two at each
such crossing. More precisely, for every $0<a<1$,
\begin{equation}\label{eq:inertia}
 \indsh(\psi_a)
 =2\#\{t\in\spec(T):t>a^{-1}\}.
\end{equation}
\end{proposition}

\begin{proof}
 To determine both the degeneracy parameters and the shape index, we study the eigenvalue problem for \(L_a\). It is convenient to write the eigenvalue as \(2-\mu\), so that the degeneracy condition corresponds to \(\mu=2\). 

 The geometric modes \eqref{eq:geometric}, corresponding to dilation and translations, span an invariant subspace of \(L_a\). Factoring out this subspace and expanding \(u\) in a Fourier series,
\(
u(\theta)=\sum_{n\in\mathbb Z}c_ne^{in\theta},
\)
reduces the problem to the three-term recurrence
\begin{equation} \label{eq:recurrence}
\mu c_n=n^2c_n+\frac a2 n(n-2)c_{n-1}
+\frac a2 n(n+2)c_{n+1},
\qquad n\ge2.
\end{equation}
The recurrence is closed for \(n\ge2\), since the coefficient of \(c_1\) vanishes when \(n=2\). The same recurrence governs both the cosine (reflection-even) and sine (reflection-odd) sectors.

To obtain a symmetric three-term recurrence, we rescale the Fourier coefficients by setting \(w_n=n^2-1\) and \(b_n=\sqrt{w_n}\,c_n\), for \(n\ge2\). So, rearranging \eqref{eq:recurrence}, we obtain  \[
\mu b_n
=n^2b_n+
\frac a2\sqrt{w_nw_{n-1}}\,b_{n-1}
+\frac a2\sqrt{w_nw_{n+1}}\,b_{n+1}.
\]
Thus, the high-frequency recurrence becomes $H(a)b=\mu b$, where
\begin{equation}\label{eq:H}
 H(a)_{nn}=n^2,\qquad
 H(a)_{n,n+1}=\tfrac a2\sqrt{w_nw_{n+1}}.
\end{equation}
On the form domain
\(
\mathcal V=\left\{b:\sum_{n\ge2}n^2|b_n|^2<\infty\right\},
\)
the quadratic form associated with \(H(a)\) is
\[
\langle H(a)b,b\rangle
=\sum_{n\ge2}n^2|b_n|^2
+a\sum_{n\ge2}\sqrt{w_nw_{n+1}}\,
\operatorname{Re}(b_n\overline{b_{n+1}}).
\]
Using \(2|xy|\le |x|^2+|y|^2\), we obtain
\[
\sum_{n\ge2}\sqrt{w_nw_{n+1}}\,|b_nb_{n+1}|
\le \frac12\sum_{n\ge2}
\left(w_n|b_n|^2+w_{n+1}|b_{n+1}|^2\right)
\le\sum_{n\ge2}w_n|b_n|^2.
\]

Thus the quadratic form is finite for every $b\in\mathcal V$.
For $0<a<1$, since $n^2=1+w_n$, it is coercive on $\mathcal V$:
\begin{equation}\label{eq:Hbound}
 \langle H(a)b,b\rangle
 \geq\|b\|^2+(1-a)\sum_{n\geq2}w_n|b_n|^2.
\end{equation}
The form is also bounded above by a constant times 
$\sum n^2|b_n|^2$. Since $\mathcal V$, equipped with the norm
$\|b\|_{\mathcal V}^2=\sum_{n\ge2}n^2|b_n|^2$,
is a Hilbert space, and the preceding upper and lower bounds
show that the form norm is equivalent to
$\|\cdot\|_{\mathcal V}$, the quadratic form is closed.
By the representation theorem for densely defined, closed,
symmetric, and lower-bounded quadratic forms, it determines
a unique self-adjoint operator \(H(a)\).

Moreover, the embedding $\mathcal V\hookrightarrow\ell^2$
is compact, since for every $b\in\mathcal V$, we have \[
\sum_{n>N}|b_n|^2
\le \frac{1}{(N+1)^2}|b|_{\mathcal V}^2.
\]
Together with the coercivity of the quadratic form, this implies that the associated self-adjoint operator  has compact resolvent, and all its eigenvalues satisfy $\mu>1$ since $0<a<1$.

For completeness, the Fourier correspondence is valid in both
directions. 
Every eigenvector \(b\) of \(H(a)\) belongs to the form domain \(\mathcal V\). Setting \(c_n=b_n/\sqrt{w_n}\) for \(n\ge2\), we obtain an \(H^2\) high-frequency Fourier series, since
\[
\sum_{n\ge2}n^4|c_n|^2
\le\frac43\sum_{n\ge2}n^2|b_n|^2<\infty.
\]
The missing low-frequency coefficients are uniquely determined by the Fourier equations \eqref{eq:recurrence} for \(n=0,1\). Indeed, since \(\mu>1\), these give
\[
c_0=0,\qquad
c_1=\frac{3a}{2(\mu-1)}c_2.
\]
The same reconstruction applies to both the cosine and sine sectors. Each eigenvector of \(H(a)\)  determines two eigenfunctions of \(L_a\), one reflection-even (a cosine series) and one reflection-odd (a sine series), both with the same coefficients, and eigenvalue \(2-\mu\). The resulting functions solve the eigenvalue equation for \(L_a\) and are smooth by elliptic regularity.
 Conversely, the Fourier coefficients of a smooth
nongeometric eigenfunction give an eigenvector of $H(a)$.
There are no missing nongeometric eigenfunctions at the
geometric eigenvalues. In the Neumann sector, $\psi_a>0$ and
$\cos\theta$ have, respectively, no zero and one interior zero,
and therefore are the first two eigenfunctions by Sturm
oscillation. In the Dirichlet sector, $\sin\theta>0$ in
$(0,\pi)$ is the first eigenfunction. All other nongeometric eigenvalues of \(L_a\)
are strictly below $1$.

Let $D$ be diagonal with $D_{nn}=n^2-2$, and let
$(Ub)_n=(-1)^nb_n$. The forms satisfy
\begin{equation}\label{eq:congruence}
 U(H(a)-2\Id)U=D^{1/2}(\Id-aT)D^{1/2}.
\end{equation}
Since \(n^2-2\) is comparable to \(n^2\) for \(n\ge2\), the map \(D^{1/2}:\mathcal V\to\ell^2\) is an isomorphism when \(\mathcal V\) is equipped with its form norm. Consequently, the change of variables \(z=D^{1/2}Ub\) preserves the dimensions of subspaces on which the quadratic form is negative, as well as its kernel. Thus, the negative directions of \(H(a)-2I\) correspond exactly to those of \(I-aT\), which occur when \(t>a^{-1}\).

 Negative
eigenvalues of $H(a)-2\Id$ are exactly positive shape
eigenvalues $2-\mu$ of $L_a$, once in each parity sector.
This proves \eqref{eq:criterion} and \eqref{eq:inertia}, with
strict inequalities excluding zero modes.

The off-diagonal entries of \(T\) have the asymptotic expansion 
\[
 T_{n,n+1}=\tfrac12+\tfrac1{2n^2}+O(n^{-3}).
\]
Consequently, $T$ is a compact perturbation of the free half-line
Jacobi operator, \(J_0\),  with off-diagonal entries $1/2$ whose essential spectrum is \([-1,1]\). By Weyl's theorem on the invariance of the essential spectrum under compact perturbations,
$
\sigma_{\mathrm{ess}}(T)=\sigma_{\mathrm{ess}}(J_0)=[-1,1].$
Moreover, an eigenvector of $T$ is uniquely determined by its first component through the three-term recurrence. Since all off-diagonal entries are strictly positive, if the first component vanishes, the entire eigenvector must vanish. Thus, every eigenvalue of $T$ outside $[-1,1]$ is simple.

Finally, if $Tz=a_*^{-1}z$ and $b_*=UD^{-1/2}z$, then, 
\begin{equation}\label{eq:crossing}
 \left.\frac{d}{da}\langle(H(a)-2\Id)b_*,b_*\rangle
 \right|_{a=a_*}
 =-\langle Tz,z\rangle=-a_*^{-1}\|z\|^2<0.
\end{equation}
By the Hellmann--Feynman formula, applied to the simple eigenvalue
$\mu(a)$ of $H(a)$, we get
\[
 \mu'(a_*)
 =\frac{\langle H'(a_*)b_*,b_*\rangle}{\|b_*\|^2}
 =-\frac{\|z\|^2}{a_*\|b_*\|^2}<0.
\]
Since $\lambda(a)=2-\mu(a)$, the associated eigenvalue of $L_a$
crosses zero upward with nonzero derivative and this occurs independently in the cosine and sine sectors.
\end{proof}

\begin{remark}  The fact that the cosine and sine sectors satisfy the same three-term recurrence, after removing the geometric modes, is a special feature of the first-harmonic family \(\psi_a(\theta)=1+a\cos\theta\). Consequently, the two sectors have identical nongeometric spectra, and the kernel of \(L_a\) is two-dimensional at each degeneracy parameter, with one eigenfunction in each sector. However, restricting to the reflection-even (Neumann) problem leaves a one-dimensional kernel, which, together with the transverse crossing, allows simple local bifurcation.
\end{remark}

\section{Spectral thresholds and index growth}\label{sec:index}

The next lemma will show that the number of positive shape eigenvalues becomes arbitrarily large as \(a\to1^-\).
The proof uses the min–max principle, but its main ingredient is the construction of test functions supported near \(\theta=\pi\), where \(\psi_a\) becomes very small.

\subsection{An explicit lower bound}
\begin{lemma}\label{lem:test}
For $N\geq3$ and $\widehat a_N=1-\tfrac12e^{-8N}$, the shape index satisfies
\[
 \indsh(\psi_{\widehat a_N})\geq2(N-2).
\]
\end{lemma}
\begin{proof}
Let $r_j=e^{-4j}$, $1\leq j\leq N$ and let $r$ be the angular distance from \(\pi\), so that \(\theta=\pi\pm r\). Then
define
\[
 v_j(\pi\pm r)=
 \begin{cases}
 \sqrt r\,\sin\bigl(\frac\pi4\log(r/r_j)\bigr),
       &r_j\leq r\leq e^4r_j,\\
 0,&\text{otherwise}.
 \end{cases}
\]
These reflection-invariant $H^1$ functions have disjoint support
interiors. Moreover, 
\(
\psi_a(\pi\pm r)
=1-a\cos r
=(1-a)+a(1-\cos r)
\)
and, 
since
\(
1-\cos r\le\frac{r^2}{2},
\)
we have
\[
\psi_a(\pi\pm r)
\le(1-a)+\frac{r^2}{2}
\]
and, thus, for $r_N\leq r\leq1$, 
\[
 \psi_{\widehat a_N}(\pi\pm r)
 \leq\tfrac12r_N^2+\tfrac12r^2\leq r^2.
\]

On either half of the support, the substitution $t=\log(r/r_j)$
gives
\[
 \int|v_j'|^2\,dr=
 \left(\tfrac14+\tfrac{\pi^2}{16}\right)
 \int\frac{v_j^2}{r^2}\,dr.
\]
It follows, from \eqref{eq:Q} and the above bound on $\psi_{\widehat a_N}$, that
\[
 Q_{\widehat a_N}[v_j]\geq
 \left(\tfrac34-\tfrac{\pi^2}{16}\right)
 \int\frac{v_j^2}{r^2}\,d\theta+\int v_j^2\,d\theta>0.
\]

We have thus constructed \(N\) functions
\(
v_1,\ldots,v_N
\)
with disjoint support interiors.
In particular, they are linearly independent, and
\(
E_N=\operatorname{span}\{v_1,\ldots,v_N\}
\)
has dimension \(N\).
By taking
\(
v=\sum_{j=1}^N\alpha_jv_j,
\)
because the supports have disjoint interiors, all mixed terms in the quadratic form vanish and
\[
Q_{\widehat a_N}[v]
=\sum_{j=1}^N|\alpha_j|^2
Q_{\widehat a_N}[v_j].
\]

Thus, their span is an $N$-dimensional positive subspace.
In the reflection-even sector only two directions are geometric, $\psi_a$ and $\cos \theta$,
corresponding to dilation and horizontal translation, with eigenvalues \(2\) and \(1\), respectively, but they are excluded when computing the shape index.
So, the min--max principle gives at least $N-2$ positive shape
eigenvalues there. 

From Proposition \(\ref{prop:jacobi}\), we know that every nongeometric eigenvalue occurs once in the cosine sector and once in the sine sector.
Therefore, the \(N-2\) positive shape eigenvalues found in the reflection-even sector are accompanied by the same number in the reflection-odd sector.
Consequently,
\[
\operatorname{ind}_{\mathrm{shape}}
(\psi_{\widehat a_N})
=2\operatorname{ind}_{\mathrm{shape,even}}
(\psi_{\widehat a_N})
\ge2(N-2),
\]
proving the lemma.
\end{proof}

\begin{proof}[Proof of the spectral threshold and index assertions in Theorem~\ref{thm:spectral}]
Lemma~\ref{lem:test} and \eqref{eq:inertia} imply that $T$ has
infinitely many eigenvalues above $1$ which  can be listed as
$t_1>t_2>\cdots>1$. We must have $t_j\downarrow1$ because there is no
accumulation outside the essential spectrum of a self-adjoint operator, and we know that
\(
\sigma_{\mathrm{ess}}(T)=[-1,1]
\). By defining $a_j=1/t_j$, the spectral claim now follows from Proposition~\ref{prop:jacobi} and,
at $a=0$, a direct verification shows that $L_0=\partial_\theta^2+2$ has shape index zero.
\end{proof}

\subsection{The sharp logarithmic asymptotic}
\begin{proof}[Proof of the asymptotic assertions in Theorem~\ref{thm:spectral}]
On $[0,\pi]$ consider the ordinary self-adjoint Neumann operator
\begin{equation}\label{eq:A}
 A_av=v''+\left(1+\frac1{\psi_a}\right)v,\ \ 
v'(0)=v'(\pi)=0.
\end{equation}

The quadratic form of $A_a$ is
\[
 q_a[v]=\int_0^\pi
 \left(\left(1+\frac1{\psi_a}\right)v^2-|v'|^2\right)\,d\theta,
\]
which is one half of \eqref{eq:Q} on the even periodic extension of $v$.
Moreover,
\[
 \langle L_a u,u\rangle_{L^2(\Sone,\psi_a^{-1}\,d\theta)}
 =\int_{\Sone}u\left(u''+\left(1+\frac1{\psi_a}\right)u\right)\,d\theta.
\]
The quadratic forms of $A_a$ and of the reflection-even
restriction of $L_a$ therefore agree up to the positive
factor arising from even extension. By the min--max
principle, their positive indices, defined as the maximal
dimensions of subspaces on which the corresponding quadratic
forms are positive definite, coincide. Hence $A_a$ and
the reflection-even restriction of $L_a$ have the same
number of strictly positive eigenvalues, counted with
multiplicity, although their eigenfunctions need not coincide.
By Proposition~\ref{prop:jacobi}, and the spectral threshold
and index assertions established above, the reflection-even restriction of
$L_a$ has exactly $k(a)+2$ strictly positive eigenvalues: the two
geometric eigenvalues $2$ and $1$, and $k(a)$ positive shape
eigenvalues.

Consequently, $A_a$ has exactly $k(a)+2$ strictly
positive Neumann eigenvalues. To estimate the number of positive eigenvalues as \(a\to1^-\), we use Sturm oscillation theory to reduce the spectral counting problem to counting the zeros of solutions of \(A_av=0\).
 To apply Sturm oscillation, let $y_a$ solve
\(
A_ay_a=0,\ y_a(0)=1,\ y_a'(0)=0,
\)
with no boundary condition imposed at \(\pi\). Denoting by \(Z(y_a)\) the number of its zeros in \((0,\pi)\), Sturm oscillation gives
\(
k(a)+1\le Z(y_a)\le k(a)+2.
\)
By Sturm separation, the zero counts of any two nontrivial solutions of \(A_av=0\) differ by at most one. Consequently, for any nontrivial solution \(v\) of \(A_av=0\), without prescribed boundary conditions,
\(
\bigl|Z(v)-(k(a)+2)\bigr|\le2,
\)
uniformly in \(a\).


Setting the spectral parameter to zero in \(A_av=\lambda v\), and letting $\varepsilon=1-a$ and $r=\pi-\theta$, we obtain
\begin{equation}\label{eq:zero-r}
 v_{rr}+q_a(r)v=0,\qquad
 q_a(r)=1+\frac1{\varepsilon+a(1-\cos r)}.
\end{equation}

Fix $R\in(0,1)$ and assume $\varepsilon$ is small enough that
$\sqrt\varepsilon<R$ and $a\geq1/2$. On
$[0,\sqrt\varepsilon]$, $q_a\leq1+\varepsilon^{-1}$, so Sturm comparison with \(y''+(1+\varepsilon^{-1})y=0\) shows that consecutive zeros are separated by at least \(\pi/\sqrt{1+\varepsilon^{-1}}\), which exceeds \(\sqrt\varepsilon\) for sufficiently small \(\varepsilon\). Consequently,
every nontrivial solution has at most one zero in 
\([0,\sqrt\varepsilon]\).

On $[R,\pi]$, $q_a$ is uniformly bounded. Sturm comparison
therefore bounds the number of zeros on these two intervals
by a constant independent of $a$.

On the middle interval, the leading potential is $2/r^2$. 
To count its oscillations, set $t=\log r$ and
$v(r)=\sqrt r\,w(t)$. Then
\begin{equation}\label{eq:log-equation}
 w_{tt}+\bigl(\omega^2+E_a(t)\bigr)w=0,\qquad
 \omega=\frac{\sqrt7}{2},\qquad
 E_a(t)=r^2+\frac{r^2}{\varepsilon+a(1-\cos r)}-2.
\end{equation}
Taylor's formula and
$\varepsilon+a(1-\cos r)\geq c r^2$ give
\[
 |E_a(\log r)|\leq C\left(r^2+\varepsilon
                              +\frac{\varepsilon}{r^2}\right).
\]
In particular,
\begin{equation}\label{eq:L1error}
 \int_{\frac12\log\varepsilon}^{\log R}|E_a(t)|\,dt\leq C.
\end{equation}
Introduce the continuous phase by
$w=\rho\sin\eta$, $w_t=\omega\rho\cos\eta$ which satisfies
\begin{equation} \label{eq:angle}
 \eta_t=\omega+\frac{E_a}{\omega}\sin^2\eta.
\end{equation}
Moreover $r^2q_a(r)-1/4\geq2/3-1/4>0$ on this interval,
because $1-\cos r\leq r^2/2$ and $r^2\geq\varepsilon$.
The phase is therefore strictly increasing. Integrating (\ref{eq:angle}) from \(
t_0=\frac12\log\varepsilon\) to
\( t_1=\log R
\), and  using
\eqref{eq:L1error}, \[
\eta(t_1)-\eta(t_0)
=\omega(t_1-t_0)+O(1).
\]

Now, we have
\(
w(t)=0 \) if and only if
\(\eta(t)=k\pi,\ k\in\mathbb Z
\)
and, since \(\eta\) is strictly increasing, it crosses each such value exactly once.
Therefore, if \(Z_{\mathrm{middle}}\) denotes the number of zeros in \((t_0,t_1)\), we have
\[
\left|
Z_{\mathrm{middle}}
-\frac{\eta(t_1)-\eta(t_0)}{\pi}
\right|\le1.
\]
The possible discrepancy comes only from the endpoints, where we might have an incomplete oscillation.

Using the preceding phase estimate,
\[
Z_{\mathrm{middle}}
=\frac{\omega}{\pi}(t_1-t_0)+O(1).
\]

Notice that the error is uniformly bounded, regardless of how many oscillations occur.
Thus, the number of zeros on the middle interval is
\[
Z_{\mathrm{middle}}= \frac{\omega}{\pi}
 \left(\log R-\tfrac12\log\varepsilon\right)+O(1)
 =\frac{\sqrt7}{4\pi}\log\frac1\varepsilon+O(1).
\]
Combining the three intervals proves the formula for $k(a)$ and, from here,
the index formula follows from \eqref{eq:index}.
At $a=a_j$, we have $k(a_j)=j-1$, which also proves
\eqref{eq:threshold-asymptotic}.
\end{proof}

\section{Local bifurcation}\label{sec:local}

Consider the perturbation $u=h-\psi_a$, where $h$ is a
solution of the prescribed logarithmic Minkowski equation
\eqref{eq:ode}. Then
\begin{equation}\label{eq:F}
 F(a,u):=u''+u+\frac{u}{\psi_a+u}=0,\qquad
 u'(0)=u'(\pi)=0,\quad \psi_a+u>0.
\end{equation}
Although \(0\le a<1\), for the local bifurcation argument, we allow \(a\) to vary in the larger interval \((-1,1)\). 
Fix $0<\alpha<1$ and let
\[
 X=\{u\in C^{2,\alpha}([0,\pi]):u'(0)=u'(\pi)=0\},
 \qquad Y=C^{0,\alpha}([0,\pi]).
\]
Since \(C^{0,\alpha}([0,\pi])\) is a Banach algebra and the reciprocal map is real analytic on its open subset of strictly positive functions, the map
\[
(a,u)\longmapsto\frac{u}{\psi_a+u}
\]
is real analytic wherever \(\psi_a+u>0\). As \(u\mapsto u''+u\) is bounded and linear from \(X\) to \(Y\), it follows that \(F\) is real analytic  on the open set
$\{(a,u)\in(-1,1)\times X:\psi_a+u>0\}$, with values in $Y$.
Its derivative with respect to $u$ at $u=0$ is
$D_uF(a,0)=A_a$, as defined in \eqref{eq:A}. Every solution \(h\) of the logarithmic Minkowski equation that is different from the Wulff solution \(\psi_a\) gives a nonzero function \(u=h-\psi_a\) satisfying
\begin{equation}\label{eq:nodal}
 u''+\left(1+\frac1h\right)u=0,\qquad h=\psi_a+u.
\end{equation}
Since this is a linear second-order equation with continuous coefficients, uniqueness for the initial-value problem implies that a nontrivial solution cannot satisfy \(u(\theta_0)=u'(\theta_0)=0\). Thus all interior zeros are simple, and the Neumann boundary conditions exclude zeros at \(0\) and \(\pi\).

We next describe the local bifurcation from the Wulff
solution at each spectral threshold. Although the
global multiplicity estimate will follow independently
from the shooting argument, we think that this local analysis is interesting as it identifies
the bifurcating branches and their nodal structure.

\begin{proposition}\label{prop:local}
For the $a_j$'s introduced earlier, there is a real-analytic local solution curve
$(a(t),u(t))$ of the nonlinear equation \(F(a,u)=0\) with
\[
 a(0)=a_j,\qquad u(0)=0,\qquad
 u(t)=t\varphi_j+O(t^2)\quad\text{in }X,
\]
where $\varphi_j$ spans $\ker A_{a_j}$. Apart from the trivial
solutions, this curve contains all solutions sufficiently close
to $(a_j,0)$. Both $\varphi_j$ and the nonzero differences $u(t)$
have exactly $j+1$ simple zeros in $(0,\pi)$ for small $t$.
\end{proposition}
\begin{proof} At \(a=a_j\), the linearized operator \(D_uF(a_j,0)=A_{a_j}:X\to Y\) has a one-dimensional kernel, spanned by \(\varphi_j\), and is Fredholm of index zero.

We next verify the transversality condition required by the Crandall--Rabinowitz theorem. Let \(\lambda(a)\) denote the simple eigenvalue of \(L_a\) in the reflection-even sector which vanishes at \(a=a_j\), and let \(\varphi(a)\) be a corresponding smoothly varying eigenfunction, with \(\varphi(a_j)=\varphi_j\). Since \(L_a=\psi_a A_a\), the eigenvalue equation can be written as
\[
A_a\varphi(a)=\frac{\lambda(a)}{\psi_a}\varphi(a).
\]

Differentiating with respect to \(a\) and evaluating at \(a=a_j\), where \(\lambda(a_j)=0\), gives
\[
(\partial_aA_a)_{a_j}\varphi_j
+A_{a_j}\dot\varphi_j
=\frac{\lambda'(a_j)}{\psi_{a_j}}\varphi_j,
\]
where \(\dot\varphi_j=\left.\partial_a\varphi(a)\right|_{a=a_j}\).
Multiplying by \(\varphi_j\), integrating over \([0,\pi]\), and using the self-adjointness of \(A_{a_j}\) with Neumann boundary conditions, we have
\[
\int_0^\pi \varphi_j A_{a_j}\dot\varphi_j\,d\theta
=
\int_0^\pi \dot\varphi_j A_{a_j}\varphi_j\,d\theta
=0,
\]
because \(A_{a_j}\varphi_j=0\). Consequently,
\[
\int_0^\pi
\varphi_j(\partial_aA_a)_{a_j}\varphi_j\,d\theta
=
\lambda'(a_j)
\int_0^\pi\frac{\varphi_j^2}{\psi_{a_j}}\,d\theta.
\]

The spectral crossing established in the Jacobi-operator analysis \eqref{eq:crossing} implies that \(\lambda'(a_j)\ne0\). Since \(\psi_{a_j}>0\) and \(\varphi_j\not\equiv0\), the right-hand side is nonzero. Therefore,
\[
\int_0^\pi
\varphi_j(\partial_aA_a)_{a_j}\varphi_j\,d\theta
\ne0.
\]

Since \(A_{a_j}\) is a self-adjoint Neumann Sturm–Liouville operator with one-dimensional kernel \(\operatorname{span}\{\varphi_j\}\), the Fredholm alternative gives
\[
\operatorname{Range}(A_{a_j})
=\left\{g\in Y:\int_0^\pi g\varphi_j\,d\theta=0\right\}.
\]

Hence \((\partial_aA_a)_{a_j}\varphi_j\) does not belong to the range of \(A_{a_j}\).
Since \(D_uF(a,0)=A_a\), this is precisely the Crandall–Rabinowitz transversality condition
\[
D_{au}F(a_j,0)[\varphi_j]
\notin\operatorname{Range}(D_uF(a_j,0)).
\]

The Crandall--Rabinowitz theorem \cite{CrandallRabinowitz},
combined with the analytic Lyapunov--Schmidt reduction, therefore
yields a real-analytic local branch of nontrivial solutions bifurcating from \((a_j,0)\), with
\[
a(0)=a_j,\qquad
u(t)=t\varphi_j+O(t^2)
\quad\text{in }X.
\]

Since \(\psi_{a_j}\ge 1-a_j>0\) and \(a(t)\to a_j\), \(u(t)\to0\) in \(C^{2,\alpha}\), the corresponding support functions
\[
h_t=\psi_{a(t)}+u(t)
\]
remain strictly positive for sufficiently small \(t\). The equation
\[
h_t''+h_t=\frac{\psi_{a(t)}}{h_t}>0
\]
then shows that their radii of curvature are strictly positive and,  thus, the bifurcating solutions correspond to smooth, strictly convex bodies.

Consider the Neumann eigenvalue problem for \(L_a\) on \([0,\pi]\), with eigenvalues numbered in decreasing order starting from index zero. The geometric eigenfunctions \(\psi_a\) and \(\cos\theta\) have respectively zero and one interior zero, and hence are the first two eigenfunctions by Sturm oscillation. At \(a=a_j\), the identity \(k(a_j)=j-1\) shows that there are exactly \(j+1\) strictly positive Neumann eigenvalues, including the two geometric ones. Consequently, the zero eigenvalue has index \(j+1\), and its eigenfunction \(\varphi_j\) has exactly \(j+1\) interior zeros by Sturm oscillation.

These zeros are simple, and \(\varphi_j\) does not vanish at either endpoint, by uniqueness for the corresponding second-order initial-value problem. Finally, since
\[
\frac{u(t)}t\longrightarrow\varphi_j
\quad\text{in }C^1([0,\pi])
\]
as \(t\to0\), each simple zero of \(\varphi_j\) gives rise to exactly one nearby zero of \(u(t)\), while no additional zeros can appear. Therefore, every nontrivial solution on the local bifurcating curve has exactly \(j+1\) simple zeros in \((0,\pi)\) for sufficiently small \(t\ne0\).
\end{proof}

\section{Existence and multiplicity of non-Wulff solutions}\label{sec:shooting}

The central idea of the nonlinear multiplicity proof is that, by varying the initial value of the support function, we can find several solutions satisfying the Neumann boundary conditions.

\subsection{Compactness and the positive initial-value problem}
\begin{lemma}\label{lem:compact}
For each $A\in(0,1)$ there exist constants $0<c_A<C_A$ such that
every positive periodic solution of \eqref{eq:ode} with
$0\leq a\leq A$ satisfies
\begin{equation}\label{eq:compact-bounds}
 c_A\leq h\leq C_A.
\end{equation}
The set of such solutions, together with their parameters,
is compact in $[0,A]\times C^{2,\alpha}(\Sone)$ for every
$\alpha\in(0,1)$.
\end{lemma}
\begin{proof}
Du's a priori estimates \cite[Theorem 1.3]{Du}, applied
with $p=0$, provide positive lower and finite upper bounds
for classical solutions in terms of the prescribed density,
in particular its positive lower bound and its
$C^\alpha$ norm. In our family,
\[
\min_{\Sone}\psi_a=1-a\geq 1-A>0,
\qquad
\sup_{0\leq a\leq A}
\|\psi_a\|_{C^\alpha(\Sone)}<\infty.
\]
Consequently, the constants in Du's estimates can be
chosen uniformly for $a\in[0,A]$, proving
\eqref{eq:compact-bounds}.
The equation then gives uniform bounds on $h''$. Periodicity implies that $h'$ vanishes at some point $\theta_0$, so
choosing the representative of $\theta_0$ at distance at most $\pi$
from $\theta$, we obtain
\[
 |h'(\theta)|
 =\left|\int_{\theta_0}^{\theta}h''(\xi)\,d\xi\right|
 \le\pi\|h''\|_{L^\infty}.
\]
Differentiating the equation repeatedly then gives uniform bounds
in every $C^k$. Compactness of the embedding
$C^3(\Sone)\hookrightarrow C^{2,\alpha}(\Sone)$ for $0<\alpha<1$,
and passage to the limit using the uniform positive lower bound on $h$,
prove the assertion.
\end{proof}

\begin{lemma}\label{lem:ivp}
For $0\leq a<1$ and $s>0$, the initial-value problem
\begin{equation}\label{eq:ivp}
 H''+H=\frac{\psi_a}{H},\qquad H(0)=s,\quad H'(0)=0
\end{equation}
has a positive solution on $[0,\pi]$. The map
$(a,s)\mapsto H(a,s;\cdot)$ is locally real analytic.
\end{lemma}
\begin{proof}
Let $f\in C^1([0,\pi])$
be positive and consider $H''+H=f/H$. Set
\[
 E=\tfrac12(H'^2+H^2)-f\log H+C_0.
\]
Writing $c=\min f>0$, one can choose $C_0$ so that
\[
 E\geq1+\tfrac14(H'^2+H^2)+c|\log H|
\]
for all $H>0$ and all values of $f$ in its bounded range.
Indeed, for $H\leq1$ the logarithmic term has a good
sign, while for $H\geq1$ its growth is dominated by $H^2/4$.
Since $E'=-f'\log H$, we have $|E'|\leq C E$.
Gronwall's inequality bounds $E$ on $[0,\pi]$, and hence
keeps $H$ positive and bounds $H,H'$. Thus, the estimate on $E$ prevents both loss of positivity and blow-up of $H$, therefore the solution extends
throughout the interval. 
Since the equation can be written as the first-order system
\[
H'=Y,\qquad
Y'=\frac{1+a\cos\theta}{H}-H,
\]
whose right-hand side is real analytic for \(H>0\), the positivity established above and standard results on analytic dependence of ODE solutions imply that \(H(a,s;\cdot)\) depends locally real analytically on \((a,s)\).
\end{proof}

\begin{proposition}\label{prop:finite}
The set of solutions $\Sa_a^{\mathrm{ref}}$ is finite for each $a\in[0,1)$.
\end{proposition}
\begin{proof}
We define the shooting function
\(
 g_a(s)=\partial_\theta H(a,s;\pi)
\) which, by Lemma~\ref{lem:ivp},
is real analytic on the connected interval $(0,\infty)$.
Its zeros correspond precisely to initial values for which the associated positive solution satisfies the Neumann condition at \(\pi\). Indeed, since \(\psi_a\) is even about both endpoints, such solutions extend by even reflection to smooth \(2\pi\)-periodic solutions.
Lemma~\ref{lem:compact} puts all zeros in a compact subinterval
of $(0,\infty)$.
The function $g_a$ is not identically zero,
since otherwise every \(s>0\) would yield a positive periodic solution with \(h(0)=s\), contradicting the uniform upper bound  \(H(a,s;0)=s\le C_A\) established in Lemma \ref{lem:compact}. The fact that a nonzero
real-analytic function has finitely many zeros in a compact
subinterval of its domain concludes the proof.
\end{proof}

\subsection{From spectral index to nonlinear multiplicity} 
Let $s_0(a)=1+a$ and, for $s\ne s_0(a)$, define
\begin{equation}\label{eq:y}
 y(a,s;\theta)=\frac{H(a,s;\theta)-\psi_a(\theta)}{s-s_0(a)}.
\end{equation}
The function extends analytically to $s=s_0(a)$, where it
equals $\partial_sH(a,s_0(a);\theta)$.
Subtracting the differential equation satisfied by the Wulff solution \(\psi_a\) from the differential equation satisfied by the shooting solution \(H(a,s;\theta)\) gives, including at the limiting value \(s=s_0(a)=1+a\),
\begin{equation}\label{eq:y-equation}
 y''+\left(1+\frac1{H(a,s;\theta)}\right)y=0,
 \qquad y(0)=1,\quad y'(0)=0.
\end{equation} Note that, although the equation for \(H\) is nonlinear, the resulting equation for the normalized difference \(y\) is linear once \(H\) is fixed.

Define the continuous lifted phase by
\begin{equation}\label{eq:phase}
 y=\rho\cos\phi,\qquad y'=-\rho\sin\phi,\qquad \phi(0)=0,
 \qquad \Phi(a,s)=\phi(a,s;\pi).
\end{equation}
Uniqueness for \eqref{eq:y-equation} implies $\rho>0$, and, differentiating,
\begin{equation}\label{eq:phase-derivative}
 \phi'=\sin^2\phi+
 \left(1+\frac1{H(a,s;\theta)}\right)\cos^2\phi>0,
\end{equation} which is positive since $H$ is positive.
Thus, the phase increases strictly with \(\theta\).
Moreover,
\(
y(\theta)=0\)
is equivalent to
\(\phi(\theta)=\frac{\pi}{2}+k\pi,
\  k\in\mathbb Z.
\)
Hence the phase allows us to count the zeros of \(y\). 
At the endpoint, the Neumann condition is
\(
y'(\pi)=0\) which is equivalent to
\(
\phi(\pi)\in\pi\mathbb Z.
\)
This motivates the definition
\(
{\Phi(a,s)=\phi(a,s;\pi).}
\)

The endpoint phase $\Phi(a,s)$ depends continuously on $(a,s)$,
including at $s=s_0(a)$. For $s\ne s_0(a)$, the Neumann condition
$H'(a,s;\pi)=0$ is equivalent to $\Phi(a,s)\in\pi\mathbb Z$.
Moreover, for $s\ne s_0(a)$, if $\Phi(a,s)=n\pi$, then
$H(a,s;\cdot)-\psi_a$ has exactly $n$ simple zeros in $(0,\pi)$.
At $s=s_0(a)$, the phase instead counts the zeros of the
nontrivial linearized solution
$y(a,s_0(a);\cdot)=\partial_sH(a,s_0(a);\cdot)$,
since $H(a,s_0(a);\cdot)-\psi_a\equiv0$.

\begin{lemma}\label{lem:phase-bounds}
Let $A\in(0,1)$. Then there exist numbers $s_-,s_+>0$ with
$s_-<s_0(a)<s_+$ for all $a\in[0,A]$, such that
\begin{equation}\label{eq:outside-phase}
 \pi<\Phi(a,s_-)<2\pi,\qquad
 \pi<\Phi(a,s_+)<2\pi\qquad(0\leq a\leq A).
\end{equation}
Moreover, if $k(a)=k$, then
\begin{equation}\label{eq:central-phase}
 \begin{cases}
 (k+1)\pi<\Phi(a,s_0(a))<(k+2)\pi,
                       &a\notin\{a_j\},\\
 \Phi(a_j,s_0(a_j))=(j+1)\pi.
 \end{cases}
\end{equation}
\end{lemma}
\begin{proof}
Choose $s_-<\min\{c_A,1\}$ and
$s_+>\max\{C_A,1+A\}$. Neither endpoint initial value can
give a periodic solution at any $a\in[0,A]$, by
Lemma~\ref{lem:compact}. Thus $\Phi(a,s_\pm)$ avoids
$\pi\mathbb Z$ on this parameter interval.

At $a=0$, the only positive periodic solution is $h\equiv1$,
see \cite[Theorem 1.5]{Du}, or the isotropic classification of Andrews
\cite{Andrews}. Therefore $\Phi(0,s)$ avoids
$\pi\mathbb Z$ on each of $(0,1)$ and $(1,\infty)$.
At $s=1$, \eqref{eq:y-equation} has solution
$y=\cos(\sqrt2\,\theta)$, whose endpoint phase lies strictly
between $\pi$ and $2\pi$. Continuity, first in $s$ and then
in $a$, proves \eqref{eq:outside-phase}.

At $s=s_0(a)$, the equation for $y$ is $A_ay=0$ with a
Neumann condition at zero. The number of strictly positive
Neumann eigenvalues of $A_a$ is $k(a)+2$.
Write $\sigma_0(a)>\sigma_1(a)>\cdots$ for its Neumann
eigenvalues, arranged in decreasing order. Apply Sturm oscillation
to the solution $v_\sigma$ of
$v_\sigma''+(1+\psi_a^{-1})v_\sigma=\sigma v_\sigma$,
with $v_\sigma(0)=1$, $v_\sigma'(0)=0$, and
define its phase $\phi_\sigma$ as in \eqref{eq:phase}.
The endpoint phase is strictly decreasing in $\sigma$.
Indeed, let $z_\sigma=\partial_\sigma v_\sigma$. Since the
initial conditions for $v_\sigma$ do not depend on $\sigma$,
we have $z_\sigma(0)=z_\sigma'(0)=0$. The Wronskian
\[
 W(\theta)=v_\sigma(\theta)z_\sigma'(\theta)
          -v_\sigma'(\theta)z_\sigma(\theta)
\]
satisfies $W'=v_\sigma^2$. Differentiating the phase relation
$\tan\phi_\sigma=-v_\sigma'/v_\sigma$ (by continuity
also at the zeros of $v_\sigma$), we obtain
\[
 \partial_\sigma\phi_\sigma(\pi)
 =-\frac{\int_0^\pi v_\sigma^2\,d\theta}
 {v_\sigma(\pi)^2+v_\sigma'(\pi)^2}<0.
\]
Thus $\sigma\mapsto\phi_\sigma(\pi)$ is strictly decreasing.
By Sturm oscillation, a Neumann eigenfunction of index $n$,
numbered starting from zero, has endpoint phase $n\pi$.
If $a$ is noncritical and $k=k(a)$, then
\[
\sigma_{k+1}(a)>0>\sigma_{k+2}(a).
\]
Strict monotonicity in $\sigma$ consequently yields
\[
(k+1)\pi=\phi_{\sigma_{k+1}(a)}(\pi)
<\phi_0(\pi)<
\phi_{\sigma_{k+2}(a)}(\pi)=(k+2)\pi.
\]
At $s=s_0(a)$ the normalized shooting solution is $y=v_0$,
so this proves the first case of \eqref{eq:central-phase}.
At a critical parameter $a=a_j$, zero is instead the Neumann
eigenvalue of index $j+1$. Hence Sturm oscillation gives
\[
\Phi(a_j,s_0(a_j))=(j+1)\pi,
\]
which proves the second case.
\end{proof}

\begin{proposition}
\label{prop:nodal}
For every $a\in(0,1)$ and each $j=1,\ldots,k(a)$,
there exist two distinct reflection-symmetric solutions
$h_{a,j}^-,h_{a,j}^+\in\Sa_a^{\mathrm{ref}}$,
different from the translated-disk solution $\psi_a$, such that
\begin{equation}\label{eq:initial-sign}
h_{a,j}^-(0)<1+a<h_{a,j}^+(0).
\end{equation}
Moreover, each difference $h_{a,j}^{\pm}-\psi_a$ has exactly
$j+1$ zeros in $(0,\pi)$.
\end{proposition}
\begin{proof}
Fix $a\in(0,1)$ and put $k=k(a)$. If $k=0$, so there is nothing to prove. Suppose $k\geq1$. By Lemma~\ref{lem:phase-bounds},
\[
\Phi(a,s_\pm)<2\pi,\qquad
\Phi(a,s_0(a))>(k+1)\pi.
\]
The last inequality also holds at a critical parameter:
if $a=a_{k+1}$, the central phase equals $(k+2)\pi$.
For each integer $n=2,\ldots,k+1$, continuity of the
endpoint phase yields one shooting value in $(s_-,s_0(a))$
and another in $(s_0(a),s_+)$ with phase $n\pi$.
They give two non-Wulff Neumann solutions whose differences
from $\psi_a$ have exactly $n$ interior zeros. Distinct
nodal numbers distinguish solutions for different $n$,
while their initial values distinguish the two at the same
level. Taking $n=j+1$ gives the stated solutions and
\eqref{eq:initial-sign}.
\end{proof}

\begin{proof}[Proof of Theorem~\ref{thm:main}]
Proposition~\ref{prop:nodal} ensures two distinct
non-Wulff solutions for each $j=1,\ldots,k(a)$ which,
together with $\psi_a$, gives
$\#\Sa_a^{\mathrm{ref}}\geq2k(a)+1$.
Finiteness follows from Proposition~\ref{prop:finite},
while the asymptotic formula for $k(a)$ in
Theorem~\ref{thm:spectral} gives the 
lower bound.
\end{proof}

\begin{proof}[Proof of Corollary~\ref{cor:explicit}]
Apply Lemma~\ref{lem:test} with $N=m+2$, and combine
the resulting shape-index estimate with
Theorems~\ref{thm:spectral} and~\ref{thm:main}.
\end{proof}

\subsection{Persistence and the small-parameter regime}
\begin{proof}[Proof of Corollary~\ref{cor:robust}]
Let $k=k(a)$ and $g(s)=g_a(s)$. Since $a$ is noncritical,
$g$ has a simple zero at $s_0=s_0(a)$. Indeed,
$g'(s_0)=y'(a,s_0;\pi)\ne0$ by
\eqref{eq:central-phase}. It therefore changes sign  as the shooting parameter \(s\) passes through \(s_0(a)=1+a\), with \(a\) fixed.
If $k\geq1$, Lemma~\ref{lem:phase-bounds} gives
$\Phi(a,s_\pm)<2\pi$ and $\Phi(a,s_0)>(k+1)\pi$.
Choose $\gamma\in(0,\pi/2)$ so that
\[
 \Phi(a,s_\pm)<2\pi-\gamma,\qquad
 \Phi(a,s_0)>(k+1)\pi+\gamma.
\]
As $s$ increases from $s_-$ to $s_0$, take the first hitting
points of the successive levels
\[
 2\pi-\gamma,\ 2\pi+\gamma,\ \ldots,
 (k+1)\pi-\gamma,\ (k+1)\pi+\gamma.
\]
As $s$ increases from $s_0$ to $s_+$, take them in reverse order.
These points delimit $2k$ disjoint shooting intervals, none
containing $s_0$.
Because
\[
 g(s)=-(s-s_0)\rho(a,s;\pi)\sin\Phi(a,s),
\]
the endpoint values of $g$ on each interval have opposite signs.
Adding a small interval about the simple zero $s_0$ gives
$2k+1$ pairwise disjoint closed intervals with strict opposite
endpoint signs. For $k=0$, only the interval about $s_0$ is needed.

For a positive $C^1$ density sufficiently close to $\psi_a$,
the initial-value solutions exist on $[0,\pi]$ by the energy
argument of Lemma~\ref{lem:ivp}, and their endpoint
derivatives depend continuously on the density and the
initial value. The finitely many strict signs persist.
Each shooting interval therefore still contains a Neumann
solution. Reflection invariance and periodicity of $f$ allow
even extension at both endpoints, producing $2k+1$ distinct
positive periodic solutions.
\end{proof}

Finally, we note that, in contrast with the multiplicity phenomenon as $a\uparrow1$, uniqueness persists near the isotropic case \(a=0\), even without imposing reflection symmetry.

\begin{proposition}\label{prop:small}
There exists $a_*>0$ such that $\Sa_a=\{\psi_a\}$ for
$0\leq a<a_*$, without any reflection assumption.
\end{proposition}
\begin{proof} Suppose, by contradiction, that there exist \(a_\ell\downarrow0\) and non-Wulff periodic solutions \(h_\ell\). By Lemma 5.1 and uniqueness in the isotropic case, after passing to a subsequence, we have \(h_\ell\to1\) in \(C^{2,\alpha}\). Consider the map
\[
F(a,h)=h''+h-\frac{\psi_a}{h}.
\]
Its derivative with respect to \(h\) at \((a,h)=(0,1)\) is
\(
D_hF(0,1)=\partial_\theta^2+2,
\)
which is invertible from \(C^{2,\alpha}(\mathbb S^1)\)  to \(C^{0,\alpha}(\mathbb S^1)\). Since \(h=\psi_a\) is a solution for every \(a\), the implicit function theorem implies that, for each \(a\) sufficiently close to \(0\), it is the unique periodic solution near \((0,1)\). This contradicts the choice of \(h_\ell\).
\end{proof}

\smallskip
\subsection*{Acknowledgments}
M.~Novaga is member of the Gruppo Nazionale per l’Analisi Matematica, la Probabilità e le loro Applicazioni (GNAMPA) of the Istituto Nazionale di Alta Matematica (INdAM). 
The work of A.~Stancu is partially supported by Natural Sciences and Engineering Research Council of Canada (NSERC) and Fonds de recherche du Qu\'ebec (FRQ).

\smallskip
\subsection*{AI statement} 
The idea of the example underlying this work is due to the authors. Generative artificial intelligence (ChatGPT, model GPT-6 Sol) contributed to the development of some technical lemmas and to the spectral analysis based on the Jacobi operator, including the corresponding proofs. The authors have carefully reviewed and verified the final manuscript, and take full responsibility for its mathematical correctness, originality, and content.

\end{document}